\documentclass[11pt]{article}
\usepackage[T1]{fontenc}
\usepackage{lmodern,amsmath,amssymb,amsthm,microtype}
\usepackage[margin=1.05in]{geometry}
\usepackage{tikz}
\usepackage[hidelinks]{hyperref}
\definecolor{cutblue}{RGB}{42,91,133}
\definecolor{cutorange}{RGB}{169,105,47}
\definecolor{wallgreen}{RGB}{36,112,99}
\hypersetup{pdftitle={The Kneser--Poulsen volume inequalities for d+4 balls},
  pdfauthor={Peiwei Wu and Qian Peng},pdfkeywords={Kneser--Poulsen conjecture, expansive motions, unions and intersections of balls, power diagrams}}
\newtheorem{theorem}{Theorem}
\newtheorem{lemma}[theorem]{Lemma}
\newcommand{\R}{\mathbb{R}}
\newcommand{\vol}{\operatorname{vol}}
\newcommand{\cupvol}{F^{\cup}}
\newcommand{\capvol}{F^{\cap}}
\newcommand{\pos}[1]{\left(#1\right)_{+}}
\title{The Kneser--Poulsen volume inequalities\\ for \(d+4\) balls}
\author{Peiwei Wu
\and Qian Peng\thanks{Corresponding author. The University of Melbourne. \href{mailto:qianpeng@student.unimelb.edu.au}{\nolinkurl{qianpeng@student.unimelb.edu.au}}.}}
\date{28 November 2026}
\begin{document}
\maketitle
\begin{abstract}
For at most \(d+4\) balls in Euclidean \(d\)-space, \(d\ge3\), an expansion
of the centers cannot decrease the volume of the union or increase the
volume of the common intersection. The radii may differ. This answers
Open Problem~13 of Bezdek and L\'angi.
\end{abstract}

\noindent\textbf{2020 Mathematics Subject Classification.} Primary 52A38; Secondary 52A40.\\
\textbf{Keywords.} Kneser--Poulsen conjecture, expansive motions, unions and intersections of balls, power diagrams.

\section{Introduction}
The Kneser--Poulsen conjecture has its origins in two independent
questions posed by Poulsen in 1954~\cite{Poulsen} and Kneser in
1955~\cite{Kneser}. In its original form, the conjecture asserts that
the volume of the union of finitely many congruent balls in Euclidean
space cannot decrease under a rearrangement that does not decrease
any of the pairwise distances between their centers. A closely related
conjecture asserts that the volume of their common intersection
cannot increase under such a rearrangement. Both conjectures are
now commonly formulated for balls of arbitrary radii.

Write \(B_d(x,r)\) for the closed Euclidean ball of radius \(r\). Given a
finite, nonempty labeled configuration \(x=(x_i)_{i=1}^N\) in \(\R^d\) and
\(r=(r_i)\in[0,\infty)^N\), put
\[
 U_d(x,r)=\vol_d\!\left(\bigcup_{i=1}^N B_d(x_i,r_i)\right),
 \qquad
 I_d(x,r)=\vol_d\!\left(\bigcap_{i=1}^N B_d(x_i,r_i)\right).
\]
We call \(q\) an expansion of \(p\) if \(\lVert p_i-p_j\rVert\le
\lVert q_i-q_j\rVert\) for all \(i,j\).

The Kneser--Poulsen conjecture, in its general form,
asserts that for every expansion \(p\to q\) in \(\R^d\)
and every choice of radii \(r\),
\[
    U_d(p,r)\le U_d(q,r),
    \qquad
    I_d(p,r)\ge I_d(q,r).
\]
Despite their intuitive geometric nature, these inequalities
remain open in general for \(d\ge 3\).

An important distinction in the study of the conjecture is that
between an expansion and a continuous expansive motion.
Although the distance inequalities compare two configurations
of points, they do not in general guarantee the existence of
a continuous motion between the configurations in the original
ambient space during which every pairwise distance is
nondecreasing. In 1998, Csik\'os~\cite{Csi} established a
variation formula for the volume of a union of balls in terms
of the velocities of the pairwise distances and the geometry
of the associated power diagram. Together with the corresponding
formula for intersections (see~\cite[Theorem~2]{BC}), this gives both
inequalities for continuous expansive motions.

For configurations with a small number of balls, Gromov
proved in 1987 that the intersection inequality holds for
\(N\le d+1\)~\cite{Gromov}. A major breakthrough was obtained
by Bezdek and Connelly~\cite{BC}, who proved both conjectures
in the plane for an arbitrary number of disks. Their approach
uses continuous expansive motions in a higher-dimensional
Euclidean space and recovers the desired volume comparisons
in the original dimension. As another consequence of their
method, they established both inequalities in arbitrary
dimension whenever \(N\le d+3\).

The case \(N=d+4\) was subsequently singled out by
Bezdek~\cite[\S6]{B2008} as the next step in the study
of the conjecture for a small number of balls.
It was later included as Open Problem~13 in the monograph
of Bezdek and L\'angi~\cite[\S3.3 and Open Problem~13, p.~261]{BL}.
Gorbovickis~\cite{G} obtained a result for configurations
with an arbitrary number of balls under a restriction
on their local intersection patterns. More precisely,
he proved the union inequality provided that the
intersection of any two balls in the initial
configuration meets at most \(d+1\) other balls.
This condition is automatically satisfied when
\(N\le d+3\), but need not hold when \(N=d+4\).

The following theorem covers all configurations with \(N\le d+4\).

\begin{theorem}\label{th:main}
Let \(d\ge3\) and \(1\le N\le d+4\). For every expansion \(p\to q\)
in \(\R^d\) and every \(r\in[0,\infty)^N\),
\[
 U_d(p,r)\le U_d(q,r),\qquad I_d(p,r)\ge I_d(q,r).
\]
\end{theorem}

This extends our result for seven balls in three dimensions~\cite{WP}
and includes eight balls in four dimensions. For related work on
intersections of balls, see the survey of Bezdek, L\'angi and
Nasz\'odi~\cite{BLN}. The conjecture also has weighted and entropic
variants~\cite{BCWeighted,AALMZ,AL25}.

\section{Proof overview}\label{sec:overview}

We use the lifting approach of Bezdek and Connelly~\cite{BC}
and take second differences in the squared radii, as suggested by
the use of higher derivatives in Gorbovickis's work~\cite{G}.
The sign of these differences reduces to convexity of the
volume of a ball cut by affine half-spaces.

\subsection{Dimensional lifting and volume recovery}

A useful feature of Euclidean geometry is that the
squared distances of a finite configuration can be
represented by its Gram matrix. Interpolating between
the Gram matrices of two configurations produces
a continuous expansive motion in a sufficiently
large Euclidean space.

For a configuration of \(N\) points, this construction
requires at most \(N-1\) dimensions. Thus, when
\(N\le d+3\), one can work in dimension \(d+2\),
which is compatible with the volume recovery argument
of Bezdek and Connelly. For \(N=d+4\), however, the
same construction may require \(d+3\) dimensions.
We instead work in dimension \(d+4\), so that the
original dimension can be recovered through a
second-order operation in the squared-radius parameter.

To see the reason for this choice, consider a
configuration \(b\) contained in
\(\R^d\times\{0\}\subset\R^{d+4}\).
For \(\sigma\ge0\), let \(F_b(\sigma)\) denote the
volume of either the union or the intersection of
the balls with squared radii \(r_i^2+\sigma\)
in \(\R^{d+4}\).

For every \(x\in\R^d\), the sections of these balls
in the four-dimensional normal fiber above \(x\)
are concentric. Their union or intersection is
therefore again a ball, possibly empty.
Since the volume of a four-dimensional ball of
squared radius \(s\ge0\) is \(\frac{\pi^2}{2}s^2\),
the volume in the original dimension can be
recovered by taking a second difference in \(\sigma\).
More precisely, we have
\[
 \lim_{h\downarrow0}
 \frac{F_b(2h)-2F_b(h)+F_b(0)}{h^2}
 =
 \begin{cases}
 \pi^2 U_d(b,r), & \text{for the union},\\
 \pi^2 I_d(b,r), & \text{for the intersection}.
 \end{cases}
\]
We justify this identity in
Section~\ref{sec:proof}.

Consequently, it suffices to establish the appropriate
monotonicity of the second differences along the
continuous expansive motion in \(\R^{d+4}\).

\subsection{Localization to clipped-ball volumes}

The variation formula of Csik\'os expresses the
derivative of the volume of a union of balls
as a sum of contributions associated with pairs
of balls. Each contribution is the product of
the velocity of the distance between the two
centers and the volume of the corresponding
wall in a truncated power diagram. There is
an analogous formula for intersections, with
the opposite sign and the corresponding farthest
power diagram.

A common shift of the squared radii does not
change the power diagram itself. It only changes
the ball by which each wall is truncated.
This observation leads us to consider the function
\[
 W_K(s)=\vol_m\{x\in K:\lVert x\rVert^2\le s\},
 \qquad s\in\R,
\]
where \(K\subset\R^m\) is an intersection of
affine half-spaces.
In particular, \(W_K(s)=0\) for \(s<0\). We write
\(t_+=\max(t,0)\) throughout the paper.

Since all pairwise distances are nondecreasing
along the motion, all the velocity coefficients
in the variation formula are nonnegative.
Thus, if the relevant functions \(W_K\) are
convex in \(s\), their second differences are
nonnegative, and the required monotonicity
of the second differences of the total
volume follows.

\subsection{The low-dimensional geometric mechanism}

The crucial observation is that a wall in a
\(D\)-dimensional power diagram lies in a
\((D-1)\)-dimensional affine hyperplane and
is determined by at most \(N-2\) additional
half-space constraints.

In our setting, \(D=d+4\), and hence
\[
 m=D-1=d+3,
 \qquad
 N-2\le m-1.
\]
This relation between the dimension and the
number of constraints allows us to choose a
family of parallel three-dimensional affine sections,
on each of which at most two nonconstant
half-space constraints remain.

The sections reduce the problem to three dimensions. For a ball cut by two
fixed half-spaces, is the volume of the remaining region convex as a function
of the squared radius?

Rotating one bounding plane at a fixed distance from the center expresses
the volume as a parallel-slab contribution plus a nonnegative superposition of convex profiles of the form
\((s-T)_+^{3/2}\). Here \(T\) is a squared distance determined by the
intersection of the two bounding planes. This is the decomposition
established in the next section. The same convexity inequality applies
to both the nearest and the farthest power diagrams, allowing us to
treat unions and intersections in a single argument.

\section{Convexity of clipped-ball volumes}
\label{sec:convexity}

\subsection{The three-dimensional case}

We begin with the three-dimensional convexity
inequality described in Section~\ref{sec:overview}.
Exact formulas for related clipped-ball volumes
appear, for example, in the work of Strobl,
Formella and P\"oschel~\cite{SFP}.
For our purpose, however, the important point
is to find a representation in which convexity
with respect to the squared radius is manifest.

\begin{lemma}\label{lem:wedge}
If \(K\subset\R^3\) is an intersection of at most two closed affine
half-spaces, \(W_K\) is convex on \(\R\).
\end{lemma}

\begin{proof}
Two nonconstant inequalities can be written \(n_1\cdot x\ge a\) and
\(n_2\cdot x\ge b\) for unit inward normals with angle
\(\alpha\in[0,\pi]\). Rotate coordinates to put the normals in the
horizontal plane. Denote the resulting volume by \(W_\alpha(s)\).
For \(0<\beta<\pi\) define
\[
 T(\beta)=\frac{a^2+b^2-2ab\cos\beta}{\sin^2\beta}.
\]

Geometrically, \(T(\beta)\) is the squared distance
from the origin to the intersection point of
the two boundary lines in the horizontal plane,
when the angle between their inward normals
is \(\beta\).
Equivalently, it is the squared distance from
the origin to the line of intersection of the
two boundary planes in \(\R^3\); see Figure~\ref{fig:arc-overlap}.

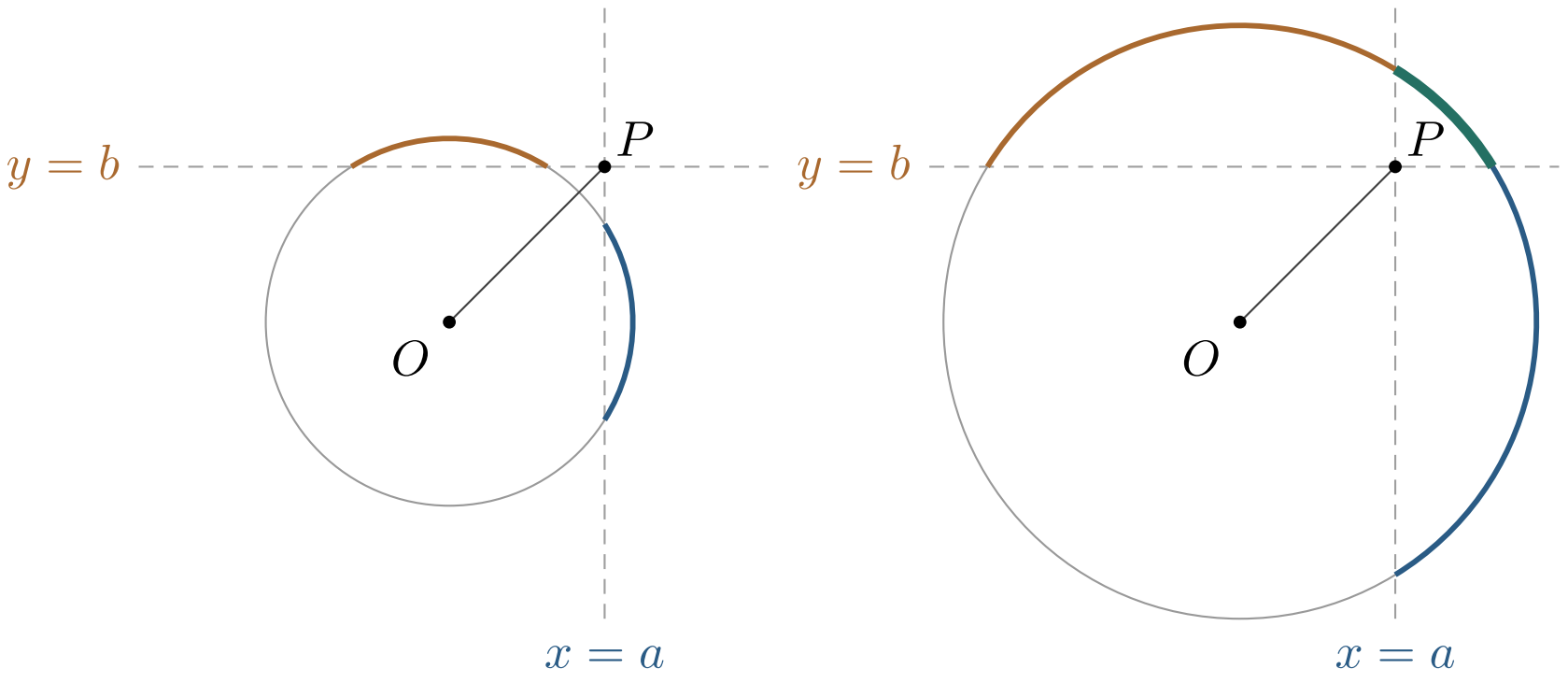
\begin{figure}[htbp]
\centering
\begin{tikzpicture}[scale=2.0, font=\small, >=stealth]
  \foreach \rad/\shift/\panel in {0.65/0/1,1.05/2.8/2}{
    \begin{scope}[shift={(\shift,0)}]
      \pgfmathsetmacro{\ang}{acos(0.55/\rad)}
      \draw[gray!80, thin] (0,0) circle (\rad);
      \draw[gray!75,densely dashed] (0.55,-1.05)--(0.55,1.13);
      \draw[gray!75,densely dashed] (-1.1,0.55)--(1.13,0.55);
      \draw[cutblue,line width=1.1pt]
        (-\ang:\rad) arc[start angle=-\ang,end angle=\ang,radius=\rad];
      \draw[cutorange,line width=1.1pt]
        ({90-\ang}:\rad) arc[start angle={90-\ang},end angle={90+\ang},radius=\rad];
      \ifnum\panel=2
        \draw[wallgreen,line width=2pt]
        ({90-\ang}:\rad) arc[start angle={90-\ang},end angle=\ang,radius=\rad];
      \fi
      \draw[black!75] (0,0)--(0.55,0.55);
      \fill (0,0) circle (0.65pt) node[below left] {$O$};
      \fill (0.55,0.55) circle (0.65pt) node[above right,inner sep=2pt] {$P$};
      \node[anchor=north,cutblue] at (0.55,-1.08) {$x=a$};
      \node[anchor=east,cutorange] at (-1.1,0.55) {$y=b$};
      \ifnum\panel=1
        \node at (0,-1.48) {\textup{(a)} $\rho^2<T(\beta)$};
      \else
        \node at (0,-1.48) {\textup{(b)} $\rho^2>T(\beta)$};
      \fi
    \end{scope}
  }
\end{tikzpicture}
\caption{Circular sections for the two half-space constraints in the
example \(a=b>0\), \(\beta=\pi/2\). The point \(P\) is the intersection
of the boundary lines and \(T(\beta)=\lVert P\rVert^2\). The thick
common arc in (b) appears when the circle crosses the threshold.}
\label{fig:arc-overlap}
\end{figure}

We compare this configuration with the one in
which the two inward normals are opposite.
The latter corresponds to a parallel slab (possibly empty),
whose volume has a simple convex representation.
The effect of rotating one of the normals
can then be recovered by integrating its
angular variation. More precisely, we will prove

\begin{equation}\label{eq:wedge}
 W_\alpha(s)=W_\pi(s)+\frac{2}{3}
      \int_\alpha^\pi\pos{s-T(\beta)}^{3/2}\,d\beta .
\end{equation}
The values of the integrand at \(0,\pi\) are immaterial. For opposite
normals,
\[
 W_\pi(s)=\pi\int_{[a,-b]}\pos{s-z^2}\,dz,
\]
with integral zero if \(a>-b\). Thus both terms in \eqref{eq:wedge}
are convex in \(s\). For at most one inequality the same slice formula
applies with a half-line or the whole line. Constant inequalities either
leave the region unchanged or make it empty.

The remaining task is to understand the
change in volume as the angle between the
two normals varies. We do this on each
horizontal circle, where the two half-space
constraints become two circular arcs.
The angular variation of their overlap
has a particularly simple form.

Fix a circle of radius \(\rho>0\) centered at the origin in the
horizontal coordinate plane.
Each constraint cuts an arc centered in the direction of its normal.
When \(|a|,|b|<\rho\), let their half-widths be
\(u=\arccos(a/\rho)\) and \(v=\arccos(b/\rho)\). Write
\(m=u+v\), \(n=|u-v|\), and \(f(t)=(m-t)_+-(n-t)_+\) for \(t\ge0\).
On the real line \(f(t)\) is the overlap length of two intervals with
these half-widths and center separation \(t\). On the circle, counting
the two possible translates, the angular overlap at separation
\(\alpha\in[0,\pi]\) is
\[
 L_\rho(\alpha)=f(\alpha)+f(2\pi-\alpha).
\]
Indeed, with the first arc represented on \([-u,u]\), the second arc
can meet it in positive length only from centers \(\alpha\) and
\(\alpha-2\pi\). Since \(n\le\min(m,2\pi-m)\), the piecewise-linear
formula gives
\begin{equation}\label{eq:angle}
 L_\rho(\alpha)-L_\rho(\pi)=
    \int_\alpha^\pi
    \mathbf{1}_{\{n<\beta<\min(m,2\pi-m)\}}\,d\beta .
\end{equation}
Taking cosines, the condition under the integral is
\[
 ab-\sqrt{\rho^2-a^2}\sqrt{\rho^2-b^2}
  <\rho^2\cos\beta<
 ab+\sqrt{\rho^2-a^2}\sqrt{\rho^2-b^2}.
\]
Squaring the equivalent absolute-value inequality and canceling gives
\(\rho^2>T(\beta)\). If either arc is empty or a full circle the
overlap is constant in \(\alpha\); the same indicator formula holds
because \(T(\beta)\ge\max(a^2,b^2)\). This last bound follows from
\(T=b^2+(b\cos\beta-a)^2/\sin^2\beta\) and its symmetric counterpart.
The exceptional radii at which an arc degenerates are null for radial
integration.

The geometric meaning of this calculation is that, for almost every
angle \(\beta\), the angular overlap decreases at unit speed precisely
when the intersection point of the two boundary lines lies strictly
inside the circle of radius \(\rho\). The threshold
for this change is therefore determined by
\(T(\beta)\).

For \(s>0\) the ball gives each horizontal radius \(\rho\le\sqrt s\)
a vertical height \(2\sqrt{s-\rho^2}\). Multiply \eqref{eq:angle} by
\(\rho\) times this height and integrate. Tonelli's theorem applies
to the nonnegative indicator integrand. For each \(\beta\) the inner
integral, interpreted as zero when \(T(\beta)\ge s\), is
\[
 \int_{\sqrt{T(\beta)}}^{\sqrt s}2\rho\sqrt{s-\rho^2}\,d\rho
   =\tfrac23\pos{s-T(\beta)}^{3/2}.
\]
This proves \eqref{eq:wedge}, which also holds for \(s\le0\).
\end{proof}

\subsection{Extension to higher dimensions}

The preceding lemma is the only low-dimensional
geometric inequality needed in the proof.
We now show that the same convexity property
holds in higher dimensions, provided that the
number of half-space constraints is strictly
smaller than the dimension.

\begin{lemma}\label{lem:wall}
If \(m\ge3\) and \(K\subset\R^m\) is cut out by at most \(m-1\)
closed affine half-spaces, then \(W_K\) is convex. The same holds for
a ball centered at any fixed point.
\end{lemma}
\begin{proof}
Translate the center to the origin. The idea is to choose a three-dimensional
subspace along which all but at most two
of the half-space constraints are constant. Set aside at most two of the
inequalities so that at most \(m-3\) remain. Take a three-dimensional
linear space \(E\) orthogonal to all the remaining normals. On a fiber
\(y+E\), \(y\in E^\perp\), the remaining inequalities are constant.
The fiber is empty or is cut out by the two inequalities set aside.
Its volume inside the ball is a function from Lemma~\ref{lem:wedge}
evaluated at \(s-\lVert y\rVert^2\). Integrating the convexity inequality
over \(E^\perp\) proves the claim.
\end{proof}

\paragraph{A limitation of the convexity argument.}
The restriction on the number of half-spaces
in Lemma~\ref{lem:wall} cannot be removed in general.
Indeed, let \(P\subset\R^{m-1}\) be a bounded
simplex with nonempty interior, and consider
\[
 K=P\times\R\subset\R^m.
\]
Then \(K\) is an intersection of \(m\) affine
half-spaces. For sufficiently large \(s\),
\[
 W_K(s)=2\int_P\sqrt{s-\lVert y\rVert^2}\,dy.
\]
The right-hand side is strictly concave in \(s\).
Thus, a direct extension of our convexity
inequality to \(m\) arbitrary half-space
constraints is false.

This example is not a counterexample to the
Kneser--Poulsen conjecture, but indicates a
limitation of the local convexity approach
used in the present paper.

\section{Proof of the main theorem}\label{sec:proof}

\subsection{Continuous expansive motions}

We now implement the strategy described in
Section~\ref{sec:overview}, beginning with
the construction of a regularized continuous
expansive motion in higher dimensions. For \(N=1\) both quantities are
translation invariant. Suppose \(N\ge2\) and first take positive radii.
Let \(G_p,G_q\) be the Gram matrices of the \(N-1\) differences from an
anchor in each configuration. The squared pairwise distances are
linear functions of the Gram matrix entries. Thus interpolation
of the Gram matrices preserves monotonicity of the prescribed
squared distances. For \(\varepsilon>0\) set
\[
 G_\varepsilon(t)=(1-t)G_p+tG_q+\varepsilon I,\qquad 0\le t\le1 .
\]

This matrix is positive definite throughout the closed interval. A
Cholesky factor \(R(t)\) satisfying \(R(t)^\mathsf{T}R(t)=G_\varepsilon(t)\)
varies smoothly since all pivots are positive. Use its columns and an
anchored zero as centers in \(\R^{N-1}\subset\R^D\), where \(D=d+4\).
The regularization adds \(\varepsilon\) to squared distances from the
anchor and \(2\varepsilon\) to squared distances between distinct
nonanchor labels. These increments are independent of time. Every
pairwise distance is therefore nondecreasing, and the centers are
affinely independent even if some original centers coincide. The
endpoints of this motion will tend to the prescribed distance data as
\(\varepsilon\downarrow0\).

\subsection{Variation of union and intersection volumes}

\begin{figure}[htbp]
\centering
\begin{tikzpicture}[scale=1.25,font=\small]
  \foreach \shift/\panel in {0/1,5.8/2}{
    \begin{scope}[shift={(\shift,0)}]
      \pgfmathsetmacro{\yy}{sqrt(1.6*1.6-1)}
      \pgfmathsetmacro{\split}{(1.6*1.6-1)/(2*1.6)}
      \foreach \xx/\y/\lab in {-1/0/i,1/0/j,0/1.6/k}{
        \draw[gray!75,thin] (\xx,\y) circle (1.6);
        \fill[black!75] (\xx,\y) circle (0.85pt)
            node[below right,inner sep=2pt] {$c_{\lab}$};
      }
      \draw[gray!70,densely dashed] (0,-1.55)--(0,3.36);
      \draw[gray!70,line width=0.5pt] (0,-\yy)--(0,\yy);
      \ifnum\panel=1
        \draw[wallgreen,line width=2.2pt] (0,-\yy)--(0,\split);
        \node at (0,-1.95) {\textup{(a)} Nearest wall};
      \else
        \draw[cutblue,line width=2.2pt] (0,\split)--(0,\yy);
        \node at (0,-1.95) {\textup{(b)} Farthest wall};
      \fi
      \fill (0,\split) circle (0.9pt) node[right,inner sep=2pt] {$v$};
      \node[anchor=south] at (0,3.36) {$H_{ij}$};
    \end{scope}
  }
\end{tikzpicture}
\caption{Nearest and farthest walls for three equal-radius disks.
The point \(v\) has equal power with respect to all three disks.
The thick segments of the bisector \(H_{ij}\), clipped to the
common disk section, are the walls entering the union and intersection
variation formulas, respectively.}
\label{fig:power-walls}
\end{figure}
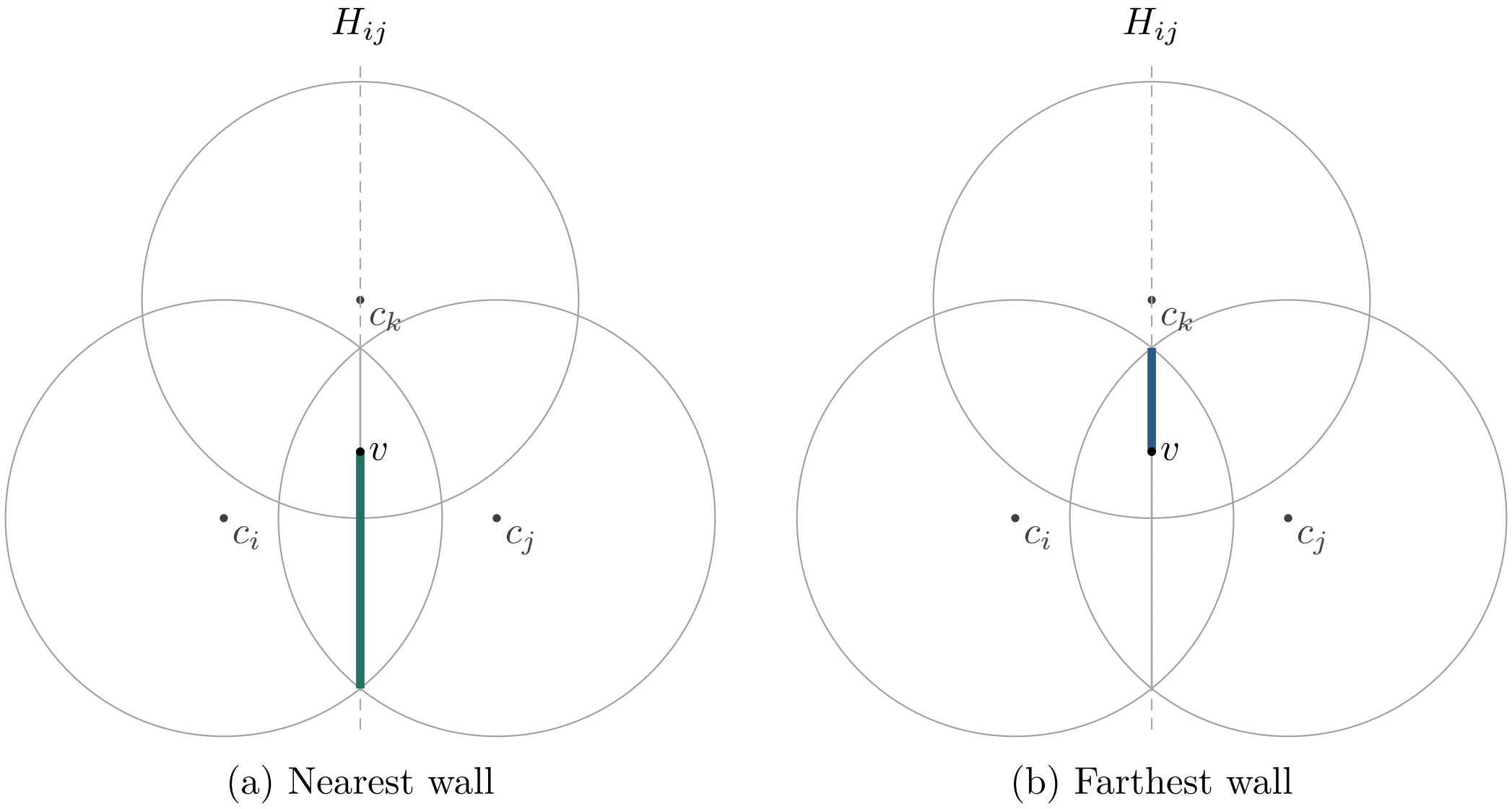

For \(\sigma\ge0\) replace each radius by \(\sqrt{r_i^2+\sigma}\).
Write \(\cupvol(t,\sigma)\) and \(\capvol(t,\sigma)\) for the
resulting union and intersection volumes in \(\R^D\). On every
closed subinterval of \((0,1)\), the motion is smooth and the
centers pairwise distinct. Let \(c_i(t)\) denote the centers and set
\(d_{ij}(t)=\lVert c_i(t)-c_j(t)\rVert\).
The Csik\'os first variation formula~\cite{Csi},
in its union and intersection forms \cite[Theorem~2]{BC}, reads
\begin{align}
 \partial_t\cupvol(t,\sigma)&=\sum_{i<j}d'_{ij}(t)
      W^{\rm near}_{ij}(t,\sigma),\label{eq:flux}\\
 -\partial_t\capvol(t,\sigma)&=\sum_{i<j}d'_{ij}(t)
      W^{\rm far}_{ij}(t,\sigma).\notag
\end{align}
Here \(W^{\rm near}_{ij}(t,\sigma)\) and
\(W^{\rm far}_{ij}(t,\sigma)\) denote the
\((D-1)\)-dimensional volumes of the truncated
walls in the nearest and farthest power
diagrams, respectively. To describe the
near wall, put \(\pi_i(x)=\lVert x-c_i(t)\rVert^2-r_i^2\) and take the
hyperplane \(H_{ij}=\{\pi_i=\pi_j\}\). In this hyperplane impose
\(\pi_i\le\pi_k\) for each \(k\ne i,j\), and clip by
\(\pi_i\le\sigma\). For the far wall reverse all the comparisons with the
other sites, retaining the same clipping inequality. Subtracting a
common \(\sigma\) from the powers preserves their order. Affine
independence guarantees that the comparison normals restricted to
\(H_{ij}\) are linearly independent: a dependence of the restrictions
would make a linear combination of \(c_k-c_i\), \(k\ne i,j\), a
multiple of \(c_j-c_i\). Thus the weak comparisons describe the closure
of the genuine common face. Clipping at tangency gives zero wall volume.
Figure~\ref{fig:power-walls} illustrates the two types of walls
in a planar example.

\subsection{Monotonicity of the second differences}
For fixed \(t\), the clipping condition defines a ball in \(H_{ij}\)
centered at the orthogonal projection of \(c_i(t)\), or the empty set
if the squared radius
\(\sigma+r_i^2-\operatorname{dist}(c_i(t),H_{ij})^2\) is negative.
Thus each wall volume in \eqref{eq:flux} has the form
\(W_K(\sigma+\text{constant})\) from Lemma~\ref{lem:wall}, with the
number of affine half-space constraints bounded by \(N-2\). Indeed,
\[
 m=D-1=d+3,\qquad N-2\le d+2=m-1 .
\]
For \(h>0\) put \(\Delta_h^2F(t)=F(t,2h)-2F(t,h)+F(t,0)\). Apply
\eqref{eq:flux} at these three fixed shifts. Convexity of every wall
and nonnegativity of each speed \(d'_{ij}\) give
\[
 \frac{d}{dt}\Delta_h^2\cupvol(t)\ge0,\qquad
 \frac{d}{dt}\Delta_h^2\capvol(t)\le0 .
\]
The mean-value theorem compares any two interior times. Continuity of the
volumes extends both comparisons to \(t=0,1\).

\subsection{Recovery of the original volumes}

It remains to recover the desired comparisons in dimension \(d\).
We first remove the Gram regularization at each fixed \(h>0\),
and then let \(h\downarrow0\).
At either endpoint the columns of \((G_b+\varepsilon I)^{1/2}\) and
an anchored zero give a congruent configuration: the labeled squared
distances agree, so an ambient isometry maps one to the other. The
positive semidefinite square root is continuous up to \(\varepsilon=0\).
The limiting centers are congruent to the original centers of \(b\)
embedded in \(\R^D\). At each of the three fixed squared-radius shifts,
the finite union and intersection volumes converge by dominated
convergence off the finitely many limiting spheres, inside a common
bounded ball. This proves the endpoint comparisons for the unregularized
configurations at each \(h\), before dividing by \(h^2\).

At an endpoint \(b\), use a rigid motion to place its centers in
\(\R^d\times\{0\}\subset\R^{d+4}\). Write \(M_b(x)\) for the maximum
over \(i\) of \(r_i^2-\lVert x-b_i\rVert^2\) in the union case and its
minimum in the intersection case. At fixed \(x\in\R^d\), the nonempty
normal sections are four-balls with a common center. The fiber of the
union or intersection has volume
\(\kappa_4\pos{M_b(x)+\sigma}^{2}\), where \(\kappa_4=\pi^2/2\).
For every real \(u\),
\[
 \frac{\pos{u+2h}^2-2\pos{u+h}^2+(u)_+^2}{h^2}
 \ \longrightarrow\ 2\mathbf{1}_{\{u\ge0\}}
 \quad (h\downarrow0).
\]
The quotient belongs to \([0,2]\), because the first derivative of
\(u\mapsto(u)_+^2\) is nondecreasing and 2-Lipschitz. For \(0<h\le1\)
its spatial support is contained in the fixed union of balls of squared
radii \(r_i^2+2\). Fubini's theorem and dominated convergence show that
\(h^{-2}\Delta_h^2 F\) tends at each endpoint to
\(\pi^2\vol_d\{x:M_b(x)\ge0\}\). The two endpoint comparisons yield
Theorem~\ref{th:main} for positive radii. For radii that can vanish,
apply this result to \(r_i+1/(k+1)\), \(k\ge0\), and let
\(k\to\infty\). The balls decrease to closed balls of radii \(r_i\).
Their common intersections do likewise, and finiteness of the label set
gives the same conclusion for their unions. Continuity from above
applies because the unions at \(k=0\) have finite volume.
This completes the proof.\hfill\(\square\)

\paragraph{Author contributions and use of AI.}
After proving the seven-ball case in three dimensions~\cite{WP},
Peiwei Wu and Qian Peng chose eight balls in four dimensions as the next
test. They set the scope of the investigation to include both volume
inequalities for arbitrary radii. We used OpenAI Codex to examine whether
the five-dimensional argument for seven balls could be adapted. Some eight-point configurations imposed incompatible sign
conditions on different edges. We worked with Codex on a lift by four
dimensions and used second differences in the squared radii to recover
the original volumes. This led to a convexity question for a three-dimensional
ball cut by two half-spaces. Codex helped develop and check the calculation
and its extension by slicing. It also assisted with the literature search,
drafting and revising the manuscript, and implementing and testing the
\href{https://github.com/PEIWEIWU-AYS/kneser-poulsen-d-plus-four-balls/releases/tag/v1.0.0}{Lean formalization}.
Both authors take responsibility for the manuscript.

\bibliographystyle{amsalpha}
\bibliography{reference}
\end{document}